\documentclass[11pt,a4paper]{article}
\usepackage{amsfonts,amsgen,amsmath,amsthm,indentfirst}

\theoremstyle{definition}
\newtheorem{case}{Case}

\newtheorem{claim}{Claim}

\newtheorem{construction}{Construction}
\newtheorem{corollary}{Corollary}

\newtheorem{lemma}{Lemma}

\newtheorem{theorem}{Theorem}

\newcounter{mathitem}
\newenvironment{mathitem}
  {\begin{list}{{$(\roman{mathitem})$}}{
   \setcounter{mathitem}{0}
   \usecounter{mathitem}
   \setlength{\topsep}{0pt plus 2pt minus 0pt}
   \setlength{\parskip}{0pt plus 2pt minus 0pt}
   \setlength{\partopsep}{0pt plus 2pt minus 0pt}
   \setlength{\parsep}{0pt plus 2pt minus 0pt}
   \setlength{\leftmargin}{25pt}
   \setlength{\itemsep}{0pt plus 2pt minus 0pt}}}
  {\end{list}}

\newcommand{\B}{\mathcal{B}}
\newcommand{\ex}{\operatorname{ex}}

\begin{document}

\title{\bf\Large Tur\'an numbers for Berge linear triangles in hypergraphs \thanks{Supported by NSFC (No. 12671417).}}
\author{Binlong Li$^{a,b}$, Minghui Yu$^{a,b}$\thanks{Corresponding author. E-mail addresses: binlongli@nwpu.edu.cn (B. Li), mhyu@mail.nwpu.edu.cn (M. Yu)}~\\[2mm]
\small $^{a}$School of Mathematics and Statistics, \\ \small Northwestern Polytechnical University, Xi'an, Shaanxi 710129, China\\
\small $^{b}$Xi'an-Budapest Joint Research Center for Combinatorics, \\ \small Northwestern Polytechnical University, Xi'an, Shaanxi 710129, China}
\date{}

\maketitle

\begin{abstract}
For hypergraphs $F$ and $H$, we say that $H$ is a Berge copy of $F$ if there exist an injection $f:V(F)\to V(H)$ and a bijection $g:E(F)\to E(H)$ such that $\{f(v):v\in e\}\subseteq g(e)$ for every $e\in E(F)$. Let $\B(F)$ denote the family of all Berge copies of $F$. Given an integer $r\geq1$, let $C_3^{+r}$ denote the $(r+2)$-uniform linear triangle obtained by extending each edge of an ordinary triangle with a separate set of $r$ new vertices.

In this paper, we consider $\ex_k(n,\B(C_3^{+r}))$, the maximum number of hyperedges in an $n$-vertex $k$-uniform hypergraph without Berge copies of $C_3^{+r}$, for every $k\geq r+3$. We prove that: (1) $\ex_4(n,\B(C_3^{+1}))=(\frac{1}{16}+o(1))n^2$; (2) for $r\geq2$ and $r+3\leq k\leq3r$, $\ex_k(n,\B(C_3^{+r}))=\varTheta(n^{\alpha(r,k)})$, where $\alpha(3,6)=3$ and $\alpha(r,k)=\max\{2,\lfloor(3r+2-k)/2\rfloor\}$ for $(r,k)\neq(3,6)$; and (3) for $r=1$ and $k\geq5$, or $r\geq2$ and $k\geq3r+1$, $n^{2-o(1)}\leq\ex_k(n,\B(C_3^{+r}))=o(n^2)$.

\medskip
\noindent {\bf Keywords:} Berge hypergraph; linear triangle; Tur\'an number.
\smallskip
\end{abstract}

\section{Introduction}\label{S1}

The study of extremal problems for triangles dates back to Mantel's theorem. In 1907, Mantel \cite{M} proved that every graph on $n$ vertices with more than $\lfloor n^2/4\rfloor$ edges contains a triangle. The present paper concerns analogous questions for linear triangles in uniform hypergraphs.

Given a positive integer $k$, a \emph{$k$-uniform hypergraph} $H=(V,E)$ consists of a vertex set $V$ and a hyperedge set $E$, where every hyperedge has size $k$. We write $e(H)=|E(H)|$. For a positive integer $m$, let $[m]=\{1,\ldots,m\}$. A set of size $k$ is called a \emph{$k$-set}. For a hypergraph $H$ and a set $S\subseteq V(H)$, let $d_H(S)$ denote the number of hyperedges of $H$ containing $S$. Given a hypergraph $F$, a hypergraph $H$ is \emph{$F$-free} if it contains no subhypergraph isomorphic to $F$. More generally, for a family $\mathcal{F}$ of hypergraphs, $H$ is \emph{$\mathcal{F}$-free} if it is $F$-free for every $F\in\mathcal{F}$. The \emph{Tur\'an number} $\ex_k(n,\mathcal{F})$ is the maximum number of hyperedges in an $n$-vertex $k$-uniform $\mathcal{F}$-free hypergraph. For a single hypergraph $F$, we write $\ex_k(n,F)$ rather than $\ex_k(n,\{F\})$. In fact, Mantel's theorem shows that the Tur\'an number of the triangle is $\ex_2(n,C_3)=\lfloor n^2/4\rfloor$.

For an integer $r\geq1$, let $C_3^{+r}$ denote the \emph{$(r+2)$-uniform linear triangle} on vertex set $\{x,y,z\}\mathbin{\dot\cup}R_1\mathbin{\dot\cup}R_2\mathbin{\dot\cup}R_3$ with hyperedge set $\{\{x,y\}\cup R_1,\{y,z\}\cup R_2,\{z,x\}\cup R_3\}$, where $|R_i|=r$ for each $i\in[3]$. In particular, we write $C_3^+=C_3^{+1}$ for the 3-uniform linear triangle.

Frankl and F\"uredi proved the following classical result.

\begin{theorem}[Frankl and F\"uredi \cite{FF}]\label{thm:FF}
For every fixed integer $r\geq1$ and all sufficiently large $n$,
\[
\ex_{r+2}(n,C_3^{+r})=\binom{n-1}{r+1}.
\]
\end{theorem}

For $r=1$, Cs\'ak\'any and Kahn \cite{CK} extended this result to all $n\geq6$ and completely characterized the extremal hypergraphs.

Given a graph or hypergraph $F$, a hypergraph $H$ is called a \emph{Berge copy of $F$}, or simply a \emph{Berge-$F$}, if there exist an injection $f:V(F)\to V(H)$ and a bijection $g:E(F)\to E(H)$ such that $\{f(v):v\in e\}\subseteq g(e)$ for every $e\in E(F)$. This notion was introduced by Gerbner and Palmer \cite{GP}. Let $\B(F)$ denote the family of all Berge copies of $F$. Thus, $\ex_k(n,\B(F))$ is the maximum number of hyperedges in an $n$-vertex $k$-uniform $\B(F)$-free hypergraph.

We next recall some extremal results for $\B(F)$-free hypergraphs. Gy\H{o}ri established the following weighted upper bound for Berge triangles.

\begin{theorem}[Gy\H{o}ri \cite{G}]\label{thm:G}
Let $H$ be an $n$-vertex $\B(C_3)$-free hypergraph. For sufficiently large $n$,
\[
\sum_{e\in E(H)}(|e|-2)\leq\frac{n^2}{8}.
\]
\end{theorem}

He further showed that the bound in Theorem \ref{thm:G} is sharp whenever $4\mid n$, with extremal constructions for both $3$-uniform and $4$-uniform hypergraphs. Specializing this inequality to these two uniformities, we obtain the following corollary.

\begin{corollary}\label{cor:G}
For sufficiently large $n$,
\[
\ex_3(n,\B(C_3))\leq\frac{n^2}{8}
\qquad\text{and}\qquad
\ex_4(n,\B(C_3))\leq\frac{n^2}{16}.
\]
\end{corollary}

Gr\'osz, Methuku and Tompkins subsequently proved the following result for higher uniformities.

\begin{theorem}[Gr\'osz et al. \cite{GMT}]\label{thm:GMT}
For every fixed integer $k\geq5$,
\[
\ex_k(n,\B(C_3))=o(n^2).
\]
\end{theorem}

Motivated by these results, we define the \emph{quadratic uniformity threshold} of a hypergraph $F$ by
\[
\operatorname{th}(F)=\min\{k_0\in\mathbb{N}:\ex_k(n,\B(F))=o(n^2)\text{ for every }k\geq k_0\}.
\]
In particular, Gy\H{o}ri's constructions and Theorem \ref{thm:GMT} show that $\operatorname{th}(C_3)=5$.

For $r\geq2$ and $r+3\leq k\leq3r$, we define
\[
\alpha(r,k)=
\begin{cases}
3, & (r,k)=(3,6),\\
\max\left\{2,\left\lfloor\dfrac{3r+2-k}{2}\right\rfloor\right\}, & \text{otherwise}.
\end{cases}
\]

In this paper, we prove the following results.

\begin{theorem}\label{thm:main}
Fix $r\geq1$ and $k\geq r+3$.
\begin{mathitem}
\item For $r=1$ and $k=4$,
\[
\ex_4(n,\B(C_3^+))=\left(\frac{1}{16}+o(1)\right)n^2.
\]
\item For $r\geq2$ and $r+3\leq k\leq3r$,
\[
\ex_k(n,\B(C_3^{+r}))=\varTheta\bigl(n^{\alpha(r,k)}\bigr).
\]
\item For $r=1$ and $k\geq5$, or $r\geq2$ and $k\geq3r+1$,
\[
n^{2-o(1)}\leq\ex_k(n,\B(C_3^{+r}))=o(n^2).
\]
\end{mathitem}
\end{theorem}

Theorem \ref{thm:main} determines the quadratic uniformity threshold for $C_3^{+r}$.

\begin{corollary}\label{cor:main}
$\operatorname{th}(C_3^{+r})=
\begin{cases}
5, & r=1,\\
3r+1, & r\geq2.
\end{cases}$
\end{corollary}

Since a Berge-$C_3^{+r}$ in an $(r+2)$-uniform hypergraph is actually a $C_3^{+r}$, Theorems \ref{thm:FF} and \ref{thm:main} determine the polynomial order of $\ex_k(n,\B(C_3^{+r}))$ for every $k\geq r+2$.

The rest of this paper is organized as follows. Section \ref{S2} presents four lower bound constructions, while Section \ref{S3} gives some useful results needed in our proofs. In Section \ref{S4}, we combine these results to prove Theorem \ref{thm:main}.

\section{Lower bound constructions}\label{S2}

In this section, we give four lower bound constructions and determine their hyperedge numbers.

\begin{construction}\label{con:X}
Given integers $k$ and $a$ with $1\leq a\leq k-1$, let $V$ be an $n$-vertex set and choose a $(k-a)$-set $A\subseteq V$. Define the $k$-uniform hypergraph $X_{n,k,a}$ by
\[
V(X_{n,k,a})=V
\quad\text{and}\quad
E(X_{n,k,a})=\{T\in\tbinom{V}{k}:A\subseteq T\}.
\]
\end{construction}

The number of hyperedges in $X_{n,k,a}$ is
\[
e(X_{n,k,a})=\binom{n-k+a}{a}
=\left(\frac{1}{a!}+o(1)\right)n^a.
\]

\begin{construction}\label{con:Y}
Given integers $k$ and $a$ with $1\leq a\leq k-1$, let $V$ be an $n$-vertex set with a partition $V=A\mathbin{\dot\cup}B$, where $|A|=\lfloor n/2\rfloor$ and $|B|=\lceil n/2\rceil$. Choose pairwise disjoint $a$-sets $A_1,\ldots,A_p\subseteq A$ and pairwise disjoint $(k-a)$-sets $B_1,\ldots,B_q\subseteq B$, where $p=\lfloor |A|/a\rfloor$ and $q=\lfloor |B|/(k-a)\rfloor$. Define the $k$-uniform hypergraph $Y_{n,k,a}$ by
\[
V(Y_{n,k,a})=V
\quad\text{and}\quad
E(Y_{n,k,a})=\{A_i\cup B_j:1\leq i\leq p,\ 1\leq j\leq q\}.
\]
\end{construction}

The number of hyperedges in $Y_{n,k,a}$ is
\[
e(Y_{n,k,a})=pq
=\left(\frac{1}{4a(k-a)}+o(1)\right)n^2.
\]

\begin{construction}\label{con:Z}
Let $V$ be an $n$-vertex set with a partition $V=A\mathbin{\dot\cup}B\mathbin{\dot\cup}C$ whose three parts are as equal as possible. We write $A=\{a_1,\ldots,a_p\}$ and $B=\{b_1,\ldots,b_q\}$, and choose pairwise disjoint $4$-sets $C_1,\ldots,C_t\subseteq C$, where $t=\lfloor|C|/4\rfloor$. Define the $6$-uniform hypergraph $Z_{n,6}$ by
\[
V(Z_{n,6})=V
\quad\text{and}\quad
E(Z_{n,6})=
\bigl\{\{a_i,b_j\}\cup C_\ell:
1\leq i\leq p,\ 1\leq j\leq q,\ 1\leq \ell\leq t\bigr\}.
\]
\end{construction}

The number of hyperedges in $Z_{n,6}$ is
\[
e(Z_{n,6})=pqt
=\left(\frac{1}{108}+o(1)\right)n^3.
\]

Let $f_k(n,v,e)$ denote the maximum number of hyperedges in an $n$-vertex $k$-uniform hypergraph such that the union of any $e$ distinct hyperedges has size greater than $v$. Alon and Shapira \cite{AS} proved the following result.

\begin{theorem}[Alon and Shapira \cite{AS}]\label{thm:AS}
For fixed integers $k$ and $s$ with $2\leq s<k$,
\[
n^{s-o(1)}
\leq f_k\bigl(n,3k-2s+1,3\bigr)
=o(n^s).
\]
\end{theorem}

\begin{construction}\label{con:W}
Given an integer $k\geq3$, by Theorem \ref{thm:AS} with $s=2$, there exists an $n$-vertex $k$-uniform hypergraph with at least $n^{2-o(1)}$ hyperedges such that the union of any three distinct hyperedges has size greater than $3k-3$. Let $W_{n,k}$ be such a hypergraph.
\end{construction}

The number of hyperedges in $W_{n,k}$ satisfies
\[
e(W_{n,k})\geq n^{2-o(1)}.
\]

\section{Preliminaries}\label{S3}

In this section, we establish some necessary lemmas used in the proof of Theorem \ref{thm:main}. We first state Hall's theorem and the triangle removal lemma in graphs.

\begin{theorem}[Hall \cite{H}]\label{thm:H}
Given a positive integer $t$, finite sets $A_1,\ldots,A_t$, and nonnegative integers $b_1,\ldots,b_t$, there exist pairwise disjoint sets $B_i\subseteq A_i$ with $|B_i|=b_i$ for every $i\in[t]$ if and only if $\left|\bigcup_{i\in I}A_i\right|\geq\sum_{i\in I}b_i$ for every $I\subseteq[t]$.
\end{theorem}

\begin{theorem}[Ruzsa and Szemer\'edi \cite{RS}]\label{thm:RS}
If an $n$-vertex graph contains $o(n^3)$ triangles, then we can delete $o(n^2)$ edges so that the remaining graph contains no triangle.
\end{theorem}

We next introduce the definitions used in the intersection semilattice method. For a hypergraph $H$ and a positive integer $s$, an \emph{$s$-star} in $H$ with kernel $K$ is an $s$-set $\{h_1,\ldots,h_s\}\subseteq E(H)$ such that $K\subseteq h_i$ for every $i\in[s]$ and $h_i\cap h_j=K$ for all distinct $i,j\in[s]$. Thus the sets $h_i\setminus K$ are pairwise disjoint.

A $k$-uniform hypergraph $H$ is \emph{$k$-partite} if its vertex set has a partition $X_1\mathbin{\dot\cup}\cdots\mathbin{\dot\cup}X_k$ such that every hyperedge meets each $X_i$ in exactly one vertex. For such a hypergraph, we define the projection $\pi:V(H)\to[k]$ by $\pi(x)=i$ whenever $x\in X_i$. For $S\subseteq V(H)$, we write $\pi(S)=\{\pi(x):x\in S\}$. A family $\mathcal{J}\subseteq 2^{[k]}$ is \emph{closed under intersection} if $J_1\cap J_2\in\mathcal{J}$ for all $J_1,J_2\in\mathcal{J}$.

We use the following form of F\"uredi's intersection semilattice theorem \cite{F}, as stated in \cite{FJS}.

\begin{theorem}[F\"uredi \cite{F}]\label{thm:F}
For positive integers $k$ and $s$, there is a constant $c=c(k,s)>0$ such that every $n$-vertex $k$-uniform hypergraph $H$ has a subhypergraph $H^*$ with $e(H^*)\geq c e(H)$ and a family $\mathcal{J}\subseteq 2^{[k]}$ satisfying the following properties.
\begin{mathitem}
\item $H^*$ is $k$-partite with a partition $V(H^*)=X_1\mathbin{\dot\cup}\cdots\mathbin{\dot\cup}X_k$.
\item For every $h\in E(H^*)$, $\mathcal{J}=\{\pi(h\cap h'):h'\in E(H^*),\ h'\neq h\}$.
\item For every $h\in E(H^*)$ and $J\in\mathcal{J}$, the set $h\cap\pi^{-1}(J)$ is the kernel of an $s$-star in $H^*$.
\item The family $\mathcal{J}$ is closed under intersection.
\end{mathitem}
\end{theorem}

A hypergraph $H^*$ satisfying properties $(i)$--$(iv)$ in Theorem \ref{thm:F} is called \emph{$(k,s)$-homogeneous}. The corresponding family $\mathcal{J}$ is its \emph{pattern family}, and the members of $\mathcal{J}$ are called \emph{patterns}. The \emph{rank} of $\mathcal{J}$ is
\[
\rho(\mathcal{J}):=\min\{|D|:D\subseteq[k]\text{ and }D\not\subseteq J
\text{ for every }J\in\mathcal{J}\}.
\]
Equivalently, $\rho(\mathcal{J})-1$ is the largest integer $p$ such that every $p$-subset of $[k]$ is contained in some member of $\mathcal{J}$.

The following bound is Proposition 3.4 of \cite{FJS}.

\begin{theorem}[F\"uredi et al. \cite{FJS}]\label{thm:FJS}
For positive integers $k$ and $s$, every $n$-vertex $(k,s)$-homogeneous hypergraph $H^*$ with pattern family $\mathcal{J}$ satisfies $e(H^*)=O\bigl(n^{\rho(\mathcal{J})}\bigr)$.
\end{theorem}

For convenience, we sometimes denote a vertex pair, an edge or a hyperedge by listing its vertices, using notation such as $ab$ for $\{a,b\}$ and $xyz$ for $\{x,y,z\}$. We write $xyzx$ for the triangle with edges $xy$, $yz$ and $zx$. If three distinct hyperedges $h_1,h_2,h_3$ form a Berge-$C_3$ on distinct vertices $x,y,z$, where $xy\subseteq h_1$, $yz\subseteq h_2$ and $zx\subseteq h_3$, then $xyzx$ is called the \emph{core triangle} of this Berge-$C_3$. For a linear triangle, its three pairwise intersection vertices form its core triangle.

The next lemma gives conditions under which three $k$-hyperedges forming a Berge-$C_3$ also form a Berge-$C_3^{+r}$.

\begin{lemma}\label{lem:expandtriangle}
Let $r\geq1$ and $k\geq2r+3$. If three distinct $k$-hyperedges $h_1,h_2,h_3$ form a Berge-$C_3$ and $|h_1\cup h_2\cup h_3|\geq3r+3$, then they form a Berge-$C_3^{+r}$.
\end{lemma}

\begin{proof}
Let $xyzx$ be the core triangle with $xy\subseteq h_1$, $yz\subseteq h_2$ and $zx\subseteq h_3$. Put $A_i=h_i\setminus\{x,y,z\}$ for $i\in[3]$. Each $A_i$ has size at least $k-3\geq2r$, and $|A_1\cup A_2\cup A_3|\geq3r$. Hence $|\bigcup_{i\in I}A_i|\geq r|I|$ for every nonempty $I\subseteq[3]$. By Theorem \ref{thm:H}, there are pairwise disjoint $r$-sets $R_i\subseteq A_i$ for $i\in[3]$. The sets $\{x,y\}\cup R_1$, $\{y,z\}\cup R_2$ and $\{z,x\}\cup R_3$ form a $C_3^{+r}$, so $h_1,h_2,h_3$ form a Berge-$C_3^{+r}$.
\end{proof}

In the following part of this section, we always assume that $H^*$ is a $k$-uniform $(k,s)$-homogeneous $\B(C_3^{+r})$-free hypergraph with pattern family $\mathcal{J}$, where $r\geq2$, $r+3\leq k\leq3r$ and $s\geq3k+1$. Since two distinct hyperedges of a $k$-partite $k$-uniform hypergraph cannot intersect in all $k$ vertex classes, $[k]\notin\mathcal{J}$. The next lemma allows us to choose $h_1,h_2,h_3$ around a fixed hyperedge $h_0$ so that $\pi(h_0\cap h_i)=J_i$ for every $i\in[3]$ and $\pi(h_i\cap h_j)=J_i\cap J_j$ for all distinct $i,j\in[3]$.

\begin{lemma}\label{lem:realization}
Let $h_0\in E(H^*)$ and $J_1,J_2,J_3\in\mathcal{J}$. There are distinct hyperedges $h_1,h_2,h_3\in E(H^*)$ such that $\pi(h_0\cap h_i)=J_i$ for every $i\in[3]$ and $\pi(h_i\cap h_j)=J_i\cap J_j$ for all distinct $i,j\in[3]$.
\end{lemma}

\begin{proof}
For each $i\in[3]$, let $K_i$ be the unique subset of $h_0$ satisfying $\pi(K_i)=J_i$. By property $(iii)$ of Theorem \ref{thm:F}, there is an $s$-star $S_i\subseteq E(H^*)$ with kernel $K_i$.

We choose $h_1,h_2,h_3$ in this order. Suppose that $h_0,\ldots,h_{i-1}$ have been chosen. Let $U_i=\bigcup_{0\leq j<i}(h_j\setminus K_i)$. For any two distinct hyperedges $h,h'\in S_i$, the sets $h\setminus K_i$ and $h'\setminus K_i$ are disjoint. Hence at most $|U_i|$ members $h\in S_i$ satisfy $(h\setminus K_i)\cap U_i\neq\emptyset$. Since $|U_i|\leq ik\leq3k<s$, we choose $h_i\in S_i$ such that $(h_i\setminus K_i)\cap(h_j\setminus K_i)=\emptyset$ for every $0\leq j<i$. Since $J_i\neq[k]$, we have $h_i\setminus K_i\neq\emptyset$. Hence $h_i\neq h_j$ for every $0\leq j<i$.

The choice of $h_i$ implies $h_i\cap h_0=K_i$. If $j<i$, then $(h_i\setminus K_i)\cap(h_j\setminus K_i)=\emptyset$, so $h_i\cap h_j\subseteq K_i$. Since $K_i\subseteq h_0$ and $h_j\cap h_0=K_j$, we have $h_i\cap h_j\subseteq K_i\cap K_j$. Since $K_i\subseteq h_i$ and $K_j\subseteq h_j$, we also have $K_i\cap K_j\subseteq h_i\cap h_j$. Therefore $h_i\cap h_j=K_i\cap K_j$ for all distinct $i,j\in[3]$. It follows from $\pi(K_i)=J_i$ that $\pi(h_0\cap h_i)=J_i$ and $\pi(h_i\cap h_j)=J_i\cap J_j$, as required.
\end{proof}

\begin{lemma}\label{lem:kernelinterval}
No pattern $J\in\mathcal{J}$ satisfies $3\leq|J|\leq\lfloor3(k-r-1)/2\rfloor$.
\end{lemma}

\begin{proof}
Suppose to the contrary that such a pattern $J$ exists. Fix $h_0\in E(H^*)$. Let $K$ be the unique subset of $h_0$ with $\pi(K)=J$. By property $(iii)$ of Theorem \ref{thm:F}, the set $K$ is the kernel of an $s$-star. We take three hyperedges $h_1,h_2,h_3$ from this star. Thus the sets $h_i\setminus K$ are pairwise disjoint.

Let $x,y,z$ be distinct vertices of $K$, and let $A_i=h_i\setminus\{x,y,z\}$ for every $i\in[3]$. For each $i\in[3]$, we have $|A_i|=k-3\geq r$. For distinct $i,j\in[3]$, we have $|A_i\cup A_j|\geq2k-|J|-3$. Since $|J|\leq \lfloor 3(k-r-1)/2\rfloor\leq2(k-r)-3$, it follows that $|A_i\cup A_j|\geq2r$. Moreover, $|A_1\cup A_2\cup A_3|\geq3k-2|J|-3$. Since $2|J|\leq2\lfloor 3(k-r-1)/2\rfloor\leq3(k-r-1)$, we have $|A_1\cup A_2\cup A_3|\geq3r$. Therefore $|\bigcup_{i\in I}A_i|\geq r|I|$ for every nonempty $I\subseteq[3]$. By Theorem \ref{thm:H}, we take pairwise disjoint $r$-sets $R_i\subseteq A_i$ for $i\in[3]$. Thus the sets $\{x,y\}\cup R_1$, $\{y,z\}\cup R_2$ and $\{z,x\}\cup R_3$ form a $C_3^{+r}$ contained in $h_1,h_2,h_3$, respectively, a contradiction.
\end{proof}

By Lemma \ref{lem:kernelinterval}, every $J\in\mathcal{J}$ satisfies
\[
|J|\leq2
\qquad\text{or}\qquad
k-1\geq|J|\geq\lfloor3(k-r-1)/2\rfloor+1=k-\lfloor(3r+2-k)/2\rfloor.
\]
We call a pattern \emph{low} in the first case and \emph{high} in the second case.

For a family $C$ of subsets of a finite set, a set $T$ is a \emph{transversal} of $C$ if $T\cap A\neq\emptyset$ for every $A\in C$. The \emph{transversal number} $\tau(C)$ is defined by
\[
\tau(C)=\min\{|T|:T\cap A\neq\emptyset\text{ for every }A\in C\}.
\]

\begin{lemma}\label{lem:rank-exception}
If $(r,k)=(3,6)$, then $\rho(\mathcal{J})\leq3$.
\end{lemma}

\begin{proof}
Suppose to the contrary that $\rho(\mathcal{J})\geq4$. By Lemma \ref{lem:kernelinterval}, every $3$-set in $[6]$ is contained in a high pattern of $\mathcal{J}$. Let $D=\{[6]\setminus J:J\in\mathcal{J},\ 4\leq|J|\leq5\}$. Thus every member of $D$ has size $1$ or $2$. If there exists a $3$-set $T$ that is a transversal of $D$, then $T$ intersects the complement of every high pattern and hence is contained in no pattern. Thus no $3$-set is a transversal of $D$. Since every set of size at most two can be extended to a $3$-set, $D$ has no transversal of size at most three. Thus $\tau(D)>3$.

For every nonempty subfamily $D'\subseteq D$, let $U=\bigcup_{A\in D'}A$. Since $\mathcal{J}$ is closed under intersection, $[6]\setminus U=\bigcap_{A\in D'}([6]\setminus A)\in\mathcal{J}$. By Lemma \ref{lem:kernelinterval}, its size $6-|U|$ is at most $2$ or at least $4$, so $|U|\neq3$. Thus no subfamily of $D$ has union of size $3$.

If $D$ contains a $1$-set $\{x\}$, then every $2$-set $D_0\in D$ contains $x$, since otherwise $|\{x\}\cup D_0|=3$. Hence the union of all $1$-sets in $D$ is a transversal of $D$ and has size at most two, contradicting $\tau(D)>3$. Now we assume that every member of $D$ is a $2$-set. Since two intersecting $2$-sets have union of size $3$, any two distinct members of $D$ are disjoint. Thus $D$ contains at most three members. By choosing one vertex from each member, we get a transversal of size at most three, contradicting $\tau(D)>3$. Therefore $\rho(\mathcal{J})\leq3$.
\end{proof}

\begin{lemma}\label{lem:rank-dsmall}
If $d:=\lfloor(3r+2-k)/2\rfloor\leq2$ and $(r,k)\neq(3,6)$, then $\rho(\mathcal{J})\leq2$.
\end{lemma}

\begin{proof}
\setcounter{claim}{0}
Suppose to the contrary that $\rho(\mathcal{J})\geq3$. Then every $2$-set in $[k]$ is contained in a pattern of $\mathcal{J}$. Let $D=\{[k]\setminus J:J\in\mathcal{J},\ k-d\leq|J|\leq k-1\}$ and $D^*=\bigcup_{A\in D}A$. Thus every member of $D$ has size $1$ or $2$.

\begin{claim}\label{claim:d2_support}
If $k\leq6$, then $|D^*|\leq1$; and if $k\geq7$, then $|D^*|\leq2$.
\end{claim}

\begin{proof}
We first assume that $k\leq6$. Since $r\geq2$ and $r+3 \leq k$, we have $r\in\{2,3\}$. If $r=3$, then $k=6$, contrary to $(r,k)\neq(3,6)$. Hence $r=2$ and $k\in\{5,6\}$. In both cases, we have $d=1$, so every member of $D$ is a $1$-set. Suppose that $\{a\},\{b\}\in D$ for distinct $a,b$. Since $\mathcal{J}$ is closed under intersection, $[k]\setminus\{a,b\}\in\mathcal{J}$. By Lemma \ref{lem:kernelinterval}, its size $k-2$ is greater than $2$ and less than $k-d$, a contradiction. Thus $|D^*|\leq1$.

Now we assume that $k\geq7$. Suppose that $|D^*|\geq3$. We choose a minimal subfamily $S\subseteq D$ such that $U=\bigcup_{S_i\in S}S_i$ has size at least $3$. For each $A\in S$, the minimality of $S$ gives $|\bigcup_{S_i\in S\setminus\{A\}}S_i|\leq2$. Since $|A|\leq2$, we have $3\leq|U|\leq4$. Since $\mathcal{J}$ is closed under intersection, $[k]\setminus U\in\mathcal{J}$. By Lemma \ref{lem:kernelinterval}, its size is at least $k-4>2$ and at most $k-3<k-d$, a contradiction. Thus $|D^*|\leq2$.
\end{proof}

\begin{claim}\label{claim:d2_triangle}
There are no distinct $J_1,J_2,J_3\in\mathcal{J}$ and distinct $a,b,c\in[k]$ such that $J_1\cap J_2=\{a\}$, $J_2\cap J_3=\{b\}$ and $J_3\cap J_1=\{c\}$.
\end{claim}

\begin{proof}
Suppose to the contrary that such patterns exist. Fix $h_0\in E(H^*)$, and let $x,y,z$ be the vertices of $h_0$ such that $\pi(x)=a$, $\pi(y)=b$ and $\pi(z)=c$. By Lemma \ref{lem:realization}, there are three distinct hyperedges $h_1,h_2,h_3$ such that $h_1\cap h_2=\{x\}$, $h_2\cap h_3=\{y\}$ and $h_3\cap h_1=\{z\}$. Since the sets $h_1\setminus(h_2\cup h_3)$, $h_2\setminus(h_3\cup h_1)$ and $h_3\setminus(h_1\cup h_2)$ are pairwise disjoint and each has size $k-2\geq r$, we can choose an $r$-set from each of them. Therefore, $h_1,h_2,h_3$ form a Berge-$C_3^{+r}$ with core triangle $xyzx$, a contradiction.
\end{proof}

If $D^*=\emptyset$, then every pattern is low. Since every $2$-set is contained in a pattern, there exist three patterns $\{a,b\}$, $\{b,c\}$ and $\{c,a\}$ for distinct $a,b,c\in[k]$, contradicting Claim \ref{claim:d2_triangle}.

If $D^*=\{a\}$, then $D=\{\{a\}\}$. Thus $[k]\setminus\{a\}$ is the only high pattern. For every $x\neq a$, the pair $\{a,x\}$ is contained in no high pattern, so it is a low pattern. We can choose distinct $x,y\in[k]\setminus\{a\}$. The patterns $\{a,x\}$, $\{a,y\}$ and $[k]\setminus\{a\}$ have pairwise intersections $\{a\}$, $\{y\}$ and $\{x\}$, contradicting Claim \ref{claim:d2_triangle}.

By Claim \ref{claim:d2_support}, we have $k\geq7$ and $|D^*|=2$. Let $D^*=\{a,b\}$.

\begin{case}
$\{a\}\in D$ and $\{b\}\in D$.
\end{case}
Since no high pattern contains both $a$ and $b$, no high pattern contains $\{a,b\}$. Since every $2$-set is contained in a pattern, $\{a,b\}$ is a low pattern. Applying Lemma \ref{lem:realization} to $[k]\setminus\{a\}$, $[k]\setminus\{b\}$ and $\{a,b\}$, we obtain hyperedges $h_1,h_2,h_3$ such that $|h_1\cap h_2|=k-2$, $h_2\cap h_3=\{x\}$ and $h_3\cap h_1=\{y\}$. We may choose $z\in h_1\cap h_2$. Thus $x,y,z$ are distinct. For $i\in[3]$, let $A_i=h_i\setminus\{x,y,z\}$. We have $|A_i|=k-2\geq r$, $|A_i\cup A_j|\geq k-1$ for distinct $i,j\in[3]$, and $|A_1\cup A_2\cup A_3|=2k-3$.

Since $k\geq7$ and $k\leq3r$, we have $r\geq3$. If $r=3$, then $k-1\geq2r$ and $2k-3\geq3r$. If $r\geq4$, the inequality $d\leq2$ gives $k\geq3r-3$, which implies the same two bounds. By Theorem \ref{thm:H}, there are pairwise disjoint $r$-sets $R_i\subseteq A_i$ for $i\in[3]$. Hence $h_1,h_2,h_3$ form a Berge-$C_3^{+r}$, a contradiction.

\begin{case}
$\{a\}\in D$ and $\{b\}\notin D$, or $\{a\}\notin D$ and $\{b\}\in D$.
\end{case}
By symmetry, we assume $\{a\}\in D$ and $\{b\}\notin D$. Since $D^*=\{a,b\}$, we have $\{a,b\}\in D$. Thus every member of $D$ contains $a$, and every high pattern does not contain $a$. For each $x\in[k]\setminus\{a,b\}$, the pairs $\{a,b\}$ and $\{a,x\}$ are contained in no high pattern, so they are low patterns. The patterns $\{a,b\}$, $\{a,x\}$ and $[k]\setminus\{a\}$ have pairwise intersections $\{a\}$, $\{x\}$ and $\{b\}$, contradicting Claim \ref{claim:d2_triangle}.

\begin{case}
$\{a\}\notin D$ and $\{b\}\notin D$.
\end{case}
In this case, $D=\{\{a,b\}\}$, so $[k]\setminus\{a,b\}$ is the only high pattern. For every $x\in[k]\setminus\{a,b\}$, none of the pairs $\{a,b\}$, $\{b,x\}$ and $\{x,a\}$ is contained in this high pattern. Hence they are low patterns, contradicting Claim \ref{claim:d2_triangle}.

Thus $\rho(\mathcal{J})\leq2$.
\end{proof}

\begin{lemma}\label{lem:rank-dlarge}
If $d:=\lfloor(3r+2-k)/2\rfloor\geq3$, then $\rho(\mathcal{J})\leq d$.
\end{lemma}

\begin{proof}
\setcounter{claim}{0}
Suppose to the contrary that $\rho(\mathcal{J})\geq d+1$. By Lemma \ref{lem:kernelinterval}, every $d$-set in $[k]$ is contained in a high pattern of $\mathcal{J}$. Let $D=\{[k]\setminus J:J\in\mathcal{J},\ k-d\leq|J|\leq k-1\}$. Thus every member of $D$ has size between $1$ and $d$.

\begin{claim}\label{claim:d3_transversal}
$\tau(D)>d$.
\end{claim}

\begin{proof}
Suppose that $D$ has a transversal of size at most $d$. We extend it to a $d$-set $D_0$. Thus $D_0$ is contained in a high pattern $J\in\mathcal{J}$. Since $[k]\setminus J\in D$ and $D_0$ is a transversal of $D$, we have $D_0\cap([k]\setminus J)\neq\emptyset$, which implies that $D_0\not\subseteq J$, a contradiction.
\end{proof}

Let $T$ be a transversal of $D$ such that $t:=|T|=\tau(D)$. By Claim \ref{claim:d3_transversal}, $t\geq d+1$. For each $x\in T$, there is $A_x\in D$ such that $A_x\cap T=\{x\}$; since otherwise $T\setminus\{x\}$ is a transversal of $D$. For every nonempty $P\subseteq T$, let $U_P=\bigcup_{x\in P}A_x$. Clearly, $U_P\cap T=P$.

\begin{claim}\label{claim:d3_union}
For every nonempty subset $T'\subseteq T$, either $|U_{T'}|\leq d$ or $|U_{T'}|\geq k-2$.
\end{claim}

\begin{proof}
For each $x\in T'$, since $A_x\in D$, $[k]\setminus A_x$ is a high pattern. Since $\mathcal{J}$ is closed under intersection, $[k]\setminus U_{T'}=\bigcap_{x\in T'}([k]\setminus A_x)\in\mathcal{J}$. By Lemma \ref{lem:kernelinterval}, $|[k]\setminus U_{T'}|\leq2$ or $|[k]\setminus U_{T'}|\geq k-d$. Thus we have $|U_{T'}|\leq d$ or $|U_{T'}|\geq k-2$.
\end{proof}

Now we take a $(d+1)$-set $T_0\subseteq T$. Since $T_0\subseteq U_{T_0}$, we have $|U_{T_0}|\geq d+1$. By Claim \ref{claim:d3_union}, $|U_{T_0}|\geq k-2$. We may choose a minimal set $P\subseteq T_0$ such that $|U_P|\geq k-2$. Let $p=|P|$. We have $p\leq|T_0|=d+1$. Since $U_P\cap T=P$, we obtain $T\setminus P\subseteq[k]\setminus U_P$. Hence $t=|T|\leq|P|+|[k]\setminus U_P|\leq p+2$. Since $t\geq d+1$, we have $p\geq d-1$. In conclusion,
\[d-1\leq p \leq d+1.\]

\begin{claim}\label{claim:d3_bound}
$k-2\leq|U_P|\leq pd/(p-1)$.
\end{claim}

\begin{proof}
By the choice of $P$, $|U_P|\geq k-2$. For each $x\in P$, let $R_x=U_P\setminus U_{P\setminus\{x\}}$. Since $p\geq d-1\geq2$, we have $P\setminus\{x\}\neq\emptyset$. By the minimality of $P$ and Claim \ref{claim:d3_union}, we have $|U_{P\setminus\{x\}}|\leq d$. Hence $|R_x|=|U_P|-|U_{P\setminus\{x\}}|\geq|U_P|-d$. The sets $R_x$, $x\in P$, are pairwise disjoint subsets of $U_P$, so $p(|U_P|-d)\leq\sum_{x\in P}|R_x|\leq|U_P|$. Thus $|U_P|\leq pd/(p-1)$.
\end{proof}

\medskip
\noindent\textbf{Case 1.} $d=3$.

By Claim \ref{claim:d3_bound}, we have $k-2\leq3p/(p-1)$. If $p\geq3$, then $k\leq6$. Since $k\geq r+3$, we have $\lfloor(3r+2-k)/2\rfloor\leq\lfloor(2k-7)/2\rfloor\leq2$, contradicting $d=3$. Since $p\geq d-1$ and $k-2\leq3p/(p-1)$, we have $p=2$ and $k\leq8$. Since $2\leq r\leq k-3$ and $d=\lfloor(3r+2-k)/2\rfloor=3$, one can compute $r=4$ and $k\in\{7,8\}$.

Since $d+1\leq t\leq p+2$, we have $t=4$. Relabel $T=\{1,2,3,4\}$ and $P=\{1,2\}$. Let $W=[k]\setminus T$ and $Q_i=A_i\setminus\{i\}$ for $i\in T$.

Suppose first that $k=7$. Then $|W|=3$. Since $|U_P|\geq5$, we have $Q_1\cup Q_2=W$. We next prove $|Q_1|=|Q_2|=2$. Suppose to the contrary that $|Q_1|=1$ or $|Q_2|=1$. Without loss of generality, we may assume that $Q_1=\{5\}$ and $Q_2=\{6,7\}$. For every $j\in\{3,4\}$, by Claim \ref{claim:d3_union}, we have $|A_j|\leq3$ and $|A_2\cup A_j|\geq5$. Hence $|Q_j|\leq2$ and $5\in Q_j$. If $|Q_j|=2$, then $|A_1\cup A_j|=4$, contradicting Claim \ref{claim:d3_union}. Thus $Q_3=Q_4=\{5\}$ and $|A_1\cup A_3\cup A_4|=4$, again contradicting Claim \ref{claim:d3_union}.

Since $Q_1\cup Q_2=W$, we can assume $Q_1=\{5,6\}$ and $Q_2=\{6,7\}$. For $j\in\{3,4\}$, we have $|A_1\cup A_j|\geq4$ and $|A_2\cup A_j|\geq4$. By Claim \ref{claim:d3_union}, we have $|A_1\cup A_j|,|A_2\cup A_j|\geq5$, so $7,5\in Q_j$. Hence $Q_3=Q_4=\{5,7\}$, and $|A_3\cup A_4|=4$, a contradiction.

Suppose second that $k=8$. Then $|W|=4$. By Claim \ref{claim:d3_union}, $|Q_i|\leq2$ for $i\in T$. Since $|U_P|\geq6$, $Q_1$ and $Q_2$ are disjoint $2$-sets with union $W$. Since $|A_1\cup A_3|\geq4$, Claim \ref{claim:d3_union} gives $|A_1\cup A_3|\geq6$, which forces $Q_3=Q_2$. Thus $|A_2\cup A_3|=4$, contradicting Claim \ref{claim:d3_union}.

\medskip
\noindent\textbf{Case 2.} $d=4$.

By Claim \ref{claim:d3_bound}, we have $k-2\leq4p/(p-1)$. If $p\geq4$, then $k\leq7$. Since $k\geq r+3$, we have $\lfloor(3r+2-k)/2\rfloor\leq\lfloor(2k-7)/2\rfloor\leq3$, contradicting $d=4$. Since $p\geq d-1$ and $k-2\leq4p/(p-1)$, we have $p=3$ and $k\leq8$. Since $2d\leq3r+2-k\leq2r-1$, we have $r\geq5$. It follows that $r=5$ and $k=8$.

Since $d+1\leq t\leq p+2$, we have $t=5$. Relabel $T=\{1,2,3,4,5\}$ and $P=\{1,2,3\}$. Let $W=[8]\setminus T$ and $Q_i=A_i\setminus\{i\}$ for $i\in T$. Since $|U_P|\geq6$, we have $Q_1\cup Q_2\cup Q_3=W$. For distinct $i,j\in P$, the minimality of $P$ and Claim \ref{claim:d3_union} give $|A_i\cup A_j|\leq4$, so $|Q_i\cup Q_j|\leq2$. If $|Q_i|\geq2$ for some $i\in P$, then $|Q_i|=2$ and $Q_j\subseteq Q_i$ for $j\in P\setminus\{i\}$, contradicting $Q_1\cup Q_2\cup Q_3=W$. Thus $|Q_i|=1$ for every $i\in P$. Since $|Q_1\cup Q_2\cup Q_3|=|W|=3$, $Q_1,Q_2,Q_3$ are distinct.

Since $|A_1\cup A_2\cup A_4|\geq5$, Claim \ref{claim:d3_union} gives $|A_1\cup A_2\cup A_4|\geq6$. Hence $Q_3\subseteq Q_4$. Applying the same argument to $A_2\cup A_3\cup A_4$ and $A_1\cup A_3\cup A_4$, we get $Q_1,Q_2\subseteq Q_4$, so $Q_4=W$. Now we have $|A_1\cup A_4|=5$, contradicting Claim \ref{claim:d3_union}.

\medskip
\noindent\textbf{Case 3.} $d\geq5$.

By Claim \ref{claim:d3_bound} and $p\geq d-1$, we get $k-2\leq pd/(p-1)\leq d(d-1)/(d-2)<d+2$. Since $k\geq r+3$, we have $d+2=\lfloor(3r+2-k)/2\rfloor+2\leq r+1\leq k-2$, a contradiction.

All three cases lead to a contradiction. Therefore $\rho(\mathcal{J})\leq d$.
\end{proof}

\section{Proof of Theorem \ref{thm:main}}\label{S4}

\noindent\textbf{Lower bound.}

(i) By Construction \ref{con:Y} with $k=4$ and $a=2$, we have $e(Y_{n,4,2})=(1/16+o(1))n^2$. Consider the complete bipartite graph with vertex classes $\{A_1,\ldots,A_p\}$ and $\{B_1,\ldots,B_q\}$, where the edge $A_iB_j$ corresponds to the hyperedge $A_i\cup B_j$. If three hyperedges of $Y_{n,4,2}$ form a Berge-$C_3^+$, then they are pairwise intersecting. Therefore, the three corresponding edges of the bipartite graph are pairwise adjacent. Since the graph is bipartite, they have a common endpoint. This endpoint determines a fixed $2$-set $S$, and the intersection of any two of the three hyperedges is $S$. However, $S$ cannot contain the three distinct core vertices of $C_3^+$. Thus $Y_{n,4,2}$ is $\B(C_3^+)$-free.

\medskip
(ii) We first assume $(r,k)=(3,6)$. By Construction \ref{con:Z}, we have $e(Z_{n,6})=(1/108+o(1))n^3$. Suppose that three hyperedges $h_s=\{a_{i_s},b_{j_s}\}\cup C_{\ell_s}$, $s\in[3]$, form a Berge-$C_3^{+3}$. If $\ell_s=\ell_t$ for distinct $s,t\in[3]$, then $|h_s\cup h_t|\leq8$. Since any two hyperedges of a Berge-$C_3^{+3}$ have union size at least nine, this is impossible. Hence $C_{\ell_1},C_{\ell_2},C_{\ell_3}$ are distinct. Since these sets are pairwise disjoint, every pairwise intersection of $h_1,h_2,h_3$ is contained in $A\cup B$. Among the three pairs $\{a_{i_s},b_{j_s}\}$, $s\in[3]$, at most one vertex of $A$ and at most one vertex of $B$ can occur in at least two pairs. Hence the union of the pairwise intersections of $h_1,h_2,h_3$ has size at most two. Since each core vertex belongs to two of these hyperedges, this union would have to contain all three core vertices of $C_3^{+3}$, which is impossible. Thus $Z_{n,6}$ is $\B(C_3^{+3})$-free.

Now we assume that $(r,k)\neq(3,6)$. Let $d=\lfloor(3r+2-k)/2\rfloor$. If $d\leq2$, then Construction \ref{con:Y} with $a=k-1$ has $(1/(4(k-1))+o(1))n^2$ hyperedges. Consider the complete bipartite graph with vertex classes $\{A_1,\ldots,A_p\}$ and $\{B_1,\ldots,B_q\}$, where the edge $A_iB_j$ corresponds to the hyperedge $A_i\cup B_j$. Three pairwise intersecting hyperedges correspond to three pairwise adjacent edges of this bipartite graph. Since the graph is bipartite, these edges have a common endpoint. If this endpoint is some $B_j$, then every pairwise intersection of the three hyperedges equals $B_j$. Since $|B_j|=1$, these intersections cannot contain the three distinct core vertices. If it is some $A_i$, then their union has size $k+2\leq3r+2$. Thus this construction is also $\B(C_3^{+r})$-free.

Finally, we assume that $d\geq3$. Construction \ref{con:X} with $a=d$ has $(1/d!+o(1))n^d$ hyperedges, and the union of any three hyperedges has size at most $k+2d\leq3r+2$. Since $C_3^{+r}$ has $3r+3$ vertices, the construction is $\B(C_3^{+r})$-free.

\medskip
(iii) By Construction \ref{con:W}, we have $e(W_{n,k})\geq n^{2-o(1)}$. If three hyperedges $h_1,h_2,h_3$ form a Berge-$C_3^{+r}$, then each of the three core vertices belongs to at least two of these hyperedges. Consequently, $|h_1|+|h_2|+|h_3|\geq |h_1\cup h_2\cup h_3|+3$. Hence $|h_1\cup h_2\cup h_3|\leq3k-3$, contrary to the defining property of $W_{n,k}$. Therefore $W_{n,k}$ is $\B(C_3^{+r})$-free.

\medskip
\noindent\textbf{Upper bound.}

(i) Let $H$ be an $n$-vertex 4-uniform $\B(C_3^+)$-free hypergraph, where $n$ is sufficiently large.

For distinct vertices $a,b\in V(H)$, let $L_{ab}$ be the graph with
\[
E(L_{ab})=\left\{xy\in\binom{V(H)\setminus\{a,b\}}{2}:abxy\in E(H)\right\}\quad\text{and}\quad V(L_{ab})=\bigcup_{xy\in E(L_{ab})}\{x,y\}.
\]
Thus $L_{ab}$ has no isolated vertices and $e(L_{ab})=d_H(ab)$. We call $ab$ \emph{high} if $d_H(ab)\geq4$, and \emph{low} otherwise.

\setcounter{claim}{0}
\begin{claim}\label{claim:e(H)}
$e(H)=O(n^2)$.
\end{claim}

\begin{proof}
Let $\partial_3{H}$ be the 3-uniform hypergraph on $V(H)$ such that $xyz\in E(\partial_3{H})$ if and only if $xyz\subseteq h$ for some $h\in E(H)$. We first prove that $\partial_3{H}$ is $C_3^+$-free. Suppose to the contrary that $f_1,f_2,f_3\in E(\partial_3{H})$ form a $C_3^+$. We can choose $h_i\in E(H)$ with $f_i\subseteq h_i$ for each $i\in[3]$. Since the union of any two hyperedges of $C_3^+$ has size $5$, the hyperedges $h_1,h_2,h_3$ are distinct. Hence they form a Berge-$C_3^+$, a contradiction. By Theorem \ref{thm:FF}, $e(\partial_3{H})=O(n^2)$.

If $d_H(T)\geq3$ for some $T=abc\in E(\partial_3{H})$, then there are distinct vertices $x,y,z\notin\{a,b,c\}$ such that $abcx$, $abcy$ and $abcz$ are hyperedges of $H$. The triples $abx$, $bcy$ and $caz$ form a $C_3^+$ and are contained in these three hyperedges, respectively, so $H$ contains a Berge-$C_3^+$. Thus $d_H(T)\leq2$ for every $T\in E(\partial_3{H})$. We have
\[
4e(H)=\sum_{T\in E(\partial_3{H})}d_H(T)
\leq2e(\partial_3{H})=O(n^2).
\]
Thus $e(H)=O(n^2)$.
\end{proof}

\begin{claim}\label{claim:linkmatching}
If $ab$ is high, then $L_{ab}$ is a matching.
\end{claim}

\begin{proof}
Suppose to the contrary that $L_{ab}$ contains two adjacent edges, say $cx$ and $cy$. Since $e(L_{ab})=d_H(ab)\geq4$, we can choose an edge $uv\in E(L_{ab})\setminus\{cx,cy,xy\}$ with $u\notin\{c,x,y\}$. The triples $abu$, $bcy$ and $cax$ form a $C_3^+$ and are contained in the distinct hyperedges $abuv$, $abcy$ and $abcx$, respectively. Thus $H$ contains a Berge-$C_3^+$, a contradiction. Hence $L_{ab}$ is a matching.
\end{proof}

\begin{claim}\label{claim:nointersectinghigh}
No hyperedge of $H$ contains two intersecting high pairs.
\end{claim}

\begin{proof}
Suppose that a hyperedge $h\in E(H)$ contains two intersecting high pairs. We can write $h=abcd$ so that $ab$ and $ac$ are high. By Claim \ref{claim:linkmatching}, $L_{ab}$ is a matching with at least four edges. Since $cd\in E(L_{ab})$, we can choose three edges $x_1x_1',x_2x_2',x_3x_3'\in E(L_{ab})\setminus\{cd\}$, which are pairwise disjoint and disjoint from the edge $cd$.

By Claim \ref{claim:linkmatching}, $L_{ac}$ is also a matching with at least four edges. Since $bd\in E(L_{ac})$, we can choose an edge $yy'\in E(L_{ac})\setminus\{bd\}$, so the edges $yy'$ and $bd$ are disjoint. Since $x_1x_1',x_2x_2',x_3x_3'$ are pairwise disjoint, we can choose one of these edges, say $xx'$, disjoint from the edge $yy'$. The triples $abx$, $bcd$ and $cay$ form a $C_3^+$ and are contained in the distinct hyperedges $abxx'$, $abcd$ and $acyy'$, respectively. Thus $H$ contains a Berge-$C_3^+$, a contradiction. Hence no hyperedge of $H$ contains two intersecting high pairs.
\end{proof}

Call a hyperedge of $H$ \emph{good} if it contains two disjoint high pairs, and \emph{bad} otherwise. Let $G$ be the family of good hyperedges and let $B=E(H)\setminus G$ be the family of bad hyperedges. By Claim \ref{claim:nointersectinghigh}, any two high pairs contained in the same hyperedge are disjoint. Consequently, every bad hyperedge contains at most one high pair and at least five low pairs.

\begin{claim}\label{claim:e(G)}
$|G|\leq n^2/16$.
\end{claim}

\begin{proof}
Suppose that three distinct hyperedges $h_1,h_2,h_3\in G$ form a Berge-$C_3$ with core triangle $xyzx$, where $xy\subseteq h_1$, $yz\subseteq h_2$ and $zx\subseteq h_3$. Put $A_i=h_i\setminus\{x,y,z\}$ for $i\in[3]$. If $A_1,A_2,A_3$ have distinct representatives $a_1,a_2,a_3$, respectively, then the triples $xya_1$, $yza_2$ and $zxa_3$ form a $C_3^+$ and are contained in $h_1,h_2,h_3$, respectively. Now $H$ contains a Berge-$C_3^+$, which is impossible. Hence $A_1,A_2,A_3$ have no system of distinct representatives.

By Theorem \ref{thm:H}, there is a set $I\subseteq[3]$ such that $|\bigcup_{i\in I}A_i|<|I|$. Since every $A_i$ is nonempty, we have $|I|\geq2$. If $|I|=2$, then the two corresponding sets are equal and have size one, which implies that the corresponding hyperedges are equal. Thus $I=[3]$ and $|A_1\cup A_2\cup A_3|\leq2$. Hence $S=h_1\cup h_2\cup h_3$ has at most five vertices. Since $h_1,h_2,h_3$ are distinct 4-sets, we have $|S|=5$.

Since $h_1$ is good, we can write $h_1=uvpq$, where $uv$ and $pq$ are disjoint high pairs. Since $h_1$ and $h_2$ are distinct 4-subsets of the 5-set $S$, we have $|h_1\cap h_2|=3$. Thus $h_2$ contains one of the pairs $uv$ and $pq$. By symmetry, we assume that $uv\subseteq h_2$. Since the two distinct edges $h_1\setminus uv$ and $h_2\setminus uv$ of $L_{uv}$ are both contained in the 3-set $S\setminus\{u,v\}$, they have a common vertex. Hence $L_{uv}$ is not a matching, contrary to Claim \ref{claim:linkmatching}. Therefore $(V(H),G)$ is $\B(C_3)$-free, and Corollary \ref{cor:G} gives $|G|\leq n^2/16$.
\end{proof}

\begin{claim}\label{claim:e(B)}
$|B|=o(n^2)$.
\end{claim}

\begin{proof}
Let $R$ be the graph on $V(H)$ whose edges are the low pairs contained in at least one bad hyperedge. We first show that $R$ has $O(n^2)$ triangles. A triangle $abca$ is \emph{internal} if $\{a,b,c\}$ is contained in a hyperedge of $H$; otherwise, it is \emph{non-internal}. Since every internal triangle is one of the four triples contained in some hyperedge of $H$, Claim \ref{claim:e(H)} gives at most $4e(H)=O(n^2)$ internal triangles.

Now let $abca$ be a non-internal triangle of $R$. We can choose three bad hyperedges $h_{ab}=ab\cup X_{ab}$, $h_{bc}=bc\cup X_{bc}$ and $h_{ca}=ca\cup X_{ca}$, where $|X_{ab}|=|X_{bc}|=|X_{ca}|=2$. Since $\{a,b,c\}$ is not contained in a hyperedge of $H$, each of the sets $X_{ab},X_{bc},X_{ca}$ is disjoint from $\{a,b,c\}$, and the hyperedges $h_{ab},h_{bc},h_{ca}$ are distinct. If $X_{ab},X_{bc},X_{ca}$ have distinct representatives $x,y,z$, respectively, then the triples $abx$, $bcy$ and $caz$ form a $C_3^+$ and are contained in $h_{ab},h_{bc},h_{ca}$, respectively, which implies that $H$ contains a Berge-$C_3^+$. Therefore these three sets have no system of distinct representatives. Since each of the sets has size $2$, Theorem \ref{thm:H} gives $X_{ab}=X_{bc}=X_{ca}=uv$.

Since $L_{uv}$ contains the triangle $abca$, it is not a matching. By Claim \ref{claim:linkmatching}, $uv$ is low, so $e(L_{uv})=d_H(uv)\leq3$. Since $ab,bc,ca\in E(L_{uv})$, we have $E(L_{uv})=\{ab,bc,ca\}$. Thus the pair $uv$ uniquely determines the triangle $abca$. It follows that $R$ has at most $\binom{n}{2}=O(n^2)$ non-internal triangles.

It follows that $R$ has $O(n^2)=o(n^3)$ triangles. Let $D_R\subseteq E(R)$ be a smallest set of edges whose deletion makes $R$ triangle-free. By Theorem \ref{thm:RS}, $|D_R|=o(n^2)$.

Since every bad hyperedge contains at least five low pairs, these pairs form either a $K_4$ or a $K_4$ minus one edge in $R$. Thus every bad hyperedge contains a triangle of $R$. We choose a maximal subfamily $B'\subseteq B$ such that no low pair is contained in two members of $B'$. Since each member of $B'$ contains at most six low pairs and each low pair is contained in at most three hyperedges of $H$, every member of $B'$ shares a low pair with at most $6(3-1)=12$ other members of $B$. By maximality, every member of $B\setminus B'$ shares a low pair with a member of $B'$, and hence $|B|\leq13|B'|$.

For each member of $B'$, we choose a triangle of $R$ contained in it. Since no low pair is contained in two members of $B'$, these triangles are edge-disjoint. Hence every set of edges whose deletion makes $R$ triangle-free has size at least $|B'|$. In particular, $|B'|\leq|D_R|$. Therefore $|B|\leq13|B'|\leq13|D_R|=o(n^2)$.
\end{proof}

By Claims \ref{claim:e(G)} and \ref{claim:e(B)}, we have $e(H)=|G|+|B|\leq n^2/16+o(n^2)$. Thus $\ex_4(n,\B(C_3^+))\leq(\frac{1}{16}+o(1))n^2$.

\medskip
(ii) We first consider $(r,k)=(3,6)$. Let $H$ be an $n$-vertex $6$-uniform $\B(C_3^{+3})$-free hypergraph. We apply Theorem \ref{thm:F} with $s=19$ to obtain a $(6,19)$-homogeneous subhypergraph $H^*$ satisfying $e(H^*)\geq c e(H)$. By Lemma \ref{lem:rank-exception} and Theorem \ref{thm:FJS}, we have $e(H^*)=O(n^3)$, and hence $e(H)=O(n^3)$.

We now assume that $(r,k)\neq(3,6)$ and set $d=\lfloor(3r+2-k)/2\rfloor$. Let $H$ be an $n$-vertex $k$-uniform $\B(C_3^{+r})$-free hypergraph. We apply Theorem \ref{thm:F} with $s=3k+1$ to obtain a $(k,3k+1)$-homogeneous subhypergraph $H^*$ satisfying $e(H^*)\geq c e(H)$. If $d\leq2$, then Lemma \ref{lem:rank-dsmall} and Theorem \ref{thm:FJS} give $e(H^*)=O(n^2)$, so $e(H)=O(n^2)$. If $d\geq3$, then Lemma \ref{lem:rank-dlarge} and Theorem \ref{thm:FJS} give $e(H^*)=O(n^d)$, so $e(H)=O(n^d)$. Therefore $e(H)=O(n^{\alpha(r,k)})$ for every $(r,k)\neq(3,6)$.

\medskip
(iii) We first consider $r\geq2$ and $k=3r+1$. Let $H$ be an $n$-vertex $k$-uniform $\B(C_3^{+r})$-free hypergraph. If three hyperedges $h_1,h_2,h_3$ form a Berge-$C_3$, then Lemma \ref{lem:expandtriangle} gives $|h_1\cup h_2\cup h_3|\leq3r+2=k+1$. Since three different $k$-sets have union of size at least $k+1$, we have $|h_1\cup h_2\cup h_3|=k+1$.

We call a $(k+1)$-set $B\subseteq V(H)$ a \emph{rich block} if it contains at least three hyperedges of $H$, and let $R$ be the family of rich blocks.

\begin{claim}\label{claim:blocklinear}
For $B_1,B_2\in R$ with $B_1\neq B_2$, we have $|B_1\cap B_2|\leq1$.
\end{claim}

\begin{proof}
Suppose to the contrary that $|B_1\cap B_2|\geq2$. Set $I=B_1\cap B_2$. We first show that there is a hyperedge $h_1\subseteq B_1$ such that $|h_1\cap I|\geq2$ and $h_1\setminus B_2\neq\emptyset$. If $|I|=2$, then at most two hyperedges $h\subseteq B_1$ satisfy $I\setminus h\neq\emptyset$. Since $B_1$ contains at least three hyperedges, there is a hyperedge $h_1\subseteq B_1$ with $I\subseteq h_1$. As $|h_1|=k>|I|$, we have $h_1\setminus I\neq\emptyset$. Since $B_1\setminus I=B_1\setminus B_2$, it follows that $h_1\setminus B_2\neq\emptyset$. If $|I|\geq3$, then every hyperedge $h\subseteq B_1$ satisfies $|h\cap I|\geq|I|-1\geq2$. Since at most one hyperedge $h\subseteq B_1$ satisfies $h\setminus B_2=\emptyset$ and $B_1$ contains at least three hyperedges, there is a hyperedge $h_1\subseteq B_1$ with $h_1\setminus B_2\neq\emptyset$. Thus the required hyperedge $h_1$ exists in both cases.

Fix such an $h_1$, and choose distinct vertices $y,z\in h_1\cap I$ and a vertex $w\in h_1\setminus B_2$. Since $B_2$ contains at least three hyperedges, at least two contain $y$ and at least two contain $z$. We choose different hyperedges $h_2,h_3\subseteq B_2$ such that $y\in h_2$ and $z\in h_3$. Since $h_2$ and $h_3$ are different $k$-subsets of $B_2$, their intersection has size $k-1$, so we can choose $x\in(h_2\cap h_3)\setminus\{y,z\}$. The hyperedges $h_2,h_1,h_3$ form a Berge-$C_3$ with core triangle $xyzx$. Moreover, $h_2\cup h_3=B_2$ and $w\notin B_2$, so $|h_1\cup h_2\cup h_3|\geq k+2=3r+3$. By Lemma \ref{lem:expandtriangle}, these hyperedges form a Berge-$C_3^{+r}$, a contradiction.
\end{proof}

\begin{claim}\label{claim:blocktriangle}
There do not exist distinct rich blocks $B_1,B_2,B_3$ and distinct vertices $x,y,z$ such that $B_1\cap B_2=\{x\}$, $B_2\cap B_3=\{y\}$ and $B_3\cap B_1=\{z\}$.
\end{claim}

\begin{proof}
Suppose to the contrary that such blocks and vertices exist. Among the $k$-subsets of $B_1$, only $B_1\setminus\{x\}$ and $B_1\setminus\{z\}$ fail to contain $\{x,z\}$. Since $B_1$ contains at least three hyperedges, we can choose a hyperedge $h_1\subseteq B_1$ with $\{x,z\}\subseteq h_1$. Applying the same argument to $B_2$ and $B_3$, we can choose hyperedges $h_2\subseteq B_2$ and $h_3\subseteq B_3$ such that $\{x,y\}\subseteq h_2$ and $\{y,z\}\subseteq h_3$.

Note that the hyperedges $h_1,h_2,h_3$ form a Berge-$C_3$ with core triangle $xyzx$. By Claim \ref{claim:blocklinear}, we have $|B_1\cup B_2\cup B_3|=3k$. Moreover, each $B_i\setminus h_i$ has size one and is contained in $B_i\setminus(B_j\cup B_\ell)$, where $\{i,j,\ell\}=\{1,2,3\}$. Therefore $|h_1\cup h_2\cup h_3|=3k-3\geq3r+3$. By Lemma \ref{lem:expandtriangle}, these hyperedges form a Berge-$C_3^{+r}$, a contradiction.
\end{proof}

\begin{claim}\label{claim:blockcount}
$|R|=o(n^2)$.
\end{claim}

\begin{proof}
Let $G$ be the graph on $V(H)$ obtained by adding all edges of the clique on each rich block. By Claim \ref{claim:blocklinear}, the edge sets of these cliques are pairwise disjoint. Hence $|R|\binom{k+1}{2}\leq\binom{n}{2}$, so $|R|=O(n^2)$.

Let $xyzx$ be a triangle of $G$. If two of its edges belong to the clique on the same rich block $B$, then $x,y,z\in B$, so all three edges belong to this clique. Otherwise, its three edges belong to cliques on three different rich blocks whose pairwise intersections are $x,y,z$, contrary to Claim \ref{claim:blocktriangle}. Thus every triangle of $G$ is contained in a unique rich block. Consequently, $G$ has $|R|\binom{k+1}{3}=O(n^2)=o(n^3)$ triangles.

By Theorem \ref{thm:RS}, there is a set $D\subseteq E(G)$ of $o(n^2)$ edges such that $G-D$ is triangle-free. The clique on every rich block contains a triangle, so $D$ contains an edge from each such clique. Since these clique edge sets are pairwise disjoint, $|R|\leq|D|=o(n^2)$.
\end{proof}

Let $H'$ be the subhypergraph of $H$ consisting of the hyperedges contained in no rich block. If three hyperedges of $H'$ form a Berge-$C_3$, then their union has size $k+1$ by the observation at the beginning of the proof and hence is a rich block containing all three hyperedges, which is impossible by the definition of $H'$. Thus $H'$ is $\B(C_3)$-free. By Theorem \ref{thm:GMT}, we have $e(H')=o(n^2)$. Since each rich block contains at most $k+1$ hyperedges, Claim \ref{claim:blockcount} gives $e(H)\leq e(H')+(k+1)|R|=o(n^2)$.

It remains to consider $r=1$ and $k\geq5$, or $r\geq2$ and $k\geq3r+2$. Let $H$ be an $n$-vertex $k$-uniform $\B(C_3^{+r})$-free hypergraph. Suppose that three distinct hyperedges $h_1,h_2,h_3\in E(H)$ form a Berge-$C_3$. Since these hyperedges are distinct, $|h_1\cup h_2\cup h_3|\geq k+1$. Moreover, $k\geq3r+2$ implies $k\geq2r+3$ and $k+1\geq3r+3$. Lemma \ref{lem:expandtriangle} shows that $h_1,h_2,h_3$ form a Berge-$C_3^{+r}$, a contradiction. Thus $H$ is $\B(C_3)$-free. By Theorem \ref{thm:GMT}, we have $e(H)=o(n^2)$.

This completes the proof of Theorem \ref{thm:main}.\hfill\qedsymbol

\section*{Acknowledgments}

The second author would like to thank Professor Jie Han for his hospitality during a visit to Beijing Institute of Technology. He also participated in the initial discussions and gave valuable suggestions that were helpful in the development of this work.

\end{document}